\documentclass{amsart}
\usepackage{graphicx} %
\numberwithin{equation}{section}
\usepackage{amsmath}
\usepackage{amssymb}
\usepackage{amsthm}
\usepackage{color}
\usepackage{enumerate}
\theoremstyle{definition}
\newtheorem{thm}{Theorem}[section]
\newtheorem{prop}[thm]{Proposition}
\newtheorem{cor}[thm]{Corollary}
\newtheorem{rem}[thm]{Remark}
\newtheorem{lemma}[thm]{Lemma}

\title
[Polynomial asymptotics for the cusp winding spectrum]{Polynomial asymptotics for the cusp winding spectrum of
Schottky groups}
\author{Yuya Arima and Johannes Jaerisch}
\date{\today}

\newcommand{\PS}{m_\delta}
\newcommand{\PSinvariant}{\mu_\delta}
\newcommand{\density}{\Phi}
\newcommand{\width}{w}
\newcommand{\inducingdomain}{\mathcal{D}}
\newcommand{\PScoding}{\widetilde{m}_{\delta,0}}
\newcommand{\PSinvariantcoding}{\widetilde{\mu}_{\delta,0}}

\address{Graduate School of Mathematics, Nagoya University,
Furocho, Chikusaku, Nagoya, 464-8602, JAPAN}
\email{yuya.arima.c0@math.nagoya-u.ac.jp, jaerisch@math.nagoya-u.ac.jp}

\thanks{The second author presented the main result of this
paper at the conference \emph{Numeration and Substitution 2025},
held at the University of Tsukuba, September 8--12, 2025.}


\begin{document}

\begin{abstract}
We show that for the cusp winding spectrum of a Fuchsian Schottky group with parabolic elements,  the rate of  convergence at infinity is polynomial, whereas for the modular group, the rate is exponential.
We employ multifractal analysis and an asymptotic expansion of the polylogarithm to derive an explicit formula for the asymptotics of the cusp winding spectrum.
\end{abstract}

\maketitle

\section{Introduction}
We investigate the cusp winding behavior of the geodesic flow on hyperbolic surfaces  with cusps. For the modular surface, it is well known that the number of successive cusp windings of a geodesic trajectory is encoded by the continued fraction digits of its endpoints \cite{series1985modular}.
From the viewpoint of multifractal analysis, the complexity of this winding behavior is reflected in a non-trivial Birkhoff spectrum, defined in \eqref{eq continued spectrum}.
For hyperbolic surfaces uniformized by a  Schottky group  with parabolic elements, the cusp winding process plays a role analogous to that of continued fraction digits. We will investigate the cusp winding spectrum associated with this process,  defined in \eqref{def:cuspwindingspectrum}. Our main result demonstrates a qualitative difference in the rate of convergence at infinity between the cusp winding spectrum for Schottky groups and the Birkhoff spectrum of continued fraction digits. %
For related results on the stochastic behavior of the cusp winding process we refer to  \cite{philipp1988, Gui1993, babi2006} and the references therein.

Before stating our main theorem, we state the   results for continued fractions which have motivated our result.
Every irrational $x\in \mathcal{I}:=(0,1)\setminus\mathbb{Q}$ has a unique continued
fraction expansion
$$
x=\frac{1}{a_{1}(x)+\frac{1}{a_{2}(x)+\frac{1}{a_{3}(x)+\dots}}},\quad a_{i}(x)\in \mathbb{N}, \quad i\in\mathbb{N}.
$$
For Lebesgue almost every $x\in\mathcal{I}$ we have $\lim_{n\rightarrow+\infty}n^{-1}\sum_{k=1}^{n}a_{k}(x)=+\infty.$
We use  $\dim_H$ to denote the Hausdorff dimension with respect to the Euclidean metric.
Iommi and Jordan \cite[Corollary 6.6]{iommi2015multifractal} have
shown that the Birkhoff spectrum
\begin{align}\label{eq continued spectrum}
\alpha\mapsto b_{\text{cf}}(\alpha):=\dim_{H}\left\{ x\in\mathcal{I}:\lim_{n\rightarrow+\infty}\frac{1}{n}\sum_{k=1}^{n}a_{k}(x)=\alpha\right\}
\end{align}
is strictly increasing and real-analytic on $(1,+\infty)$ and satisfies
$\lim_{\alpha\rightarrow+\infty}b_{\text{cf}}(\alpha)=1$.
By combining \cite[Lemma 4.4]{iommi2015multifractal} and \cite[Theorem 1 and Theorem 2]{cesaratto2006hausdorff},
we obtain that, with $\tilde{\gamma}$ denoting the {Euler-Mascheroni constant},
\begin{equation}
\lim_{\alpha\to+\infty}(1-b_{\text{cf}}(\alpha))2^{\alpha}=\frac{{6}e^{-1-\tilde{\gamma}}}{\pi^{2}}.\label{eq:cfconv}
\end{equation}
We will reveal the unexpected phenomenon that, in contrast to \eqref{eq:cfconv}, the rate of convergence for the cusp winding spectrum of Schottky groups is polynomial.
In order to obtain this result, we develop a new technique  that applies results on the asymptotic behavior of the polylogarithm to multifractal analysis.

To state our main result, we begin with the definition of a
Schottky group \cite[Definition 1.1]{Dal}. Let $(\mathbb{D},d)$ denote the Poincar{\'e} disk model
of two-dimensional hyperbolic space with boundary $\partial\mathbb{D}=\{z\in\mathbb{D}:|z|=1\}$. { For general background on Fuchsian groups we refer to \cite{Dal, beardon2012geometry}.}
A non-elementary torsion-free
Fuchsian group $G$ is called a Schottky group if there exists a point $0\in \mathbb{D}$ such that the  Dirichlet fundamental domain
\[
F:=\bigcap_{g\in G\setminus\left\{ \text{id}\right\} }\left\{ z\in\mathbb{D}: d(z,0)<d(z,g(0))\right\}
\]
satisfies the following:
\begin{itemize}
    \item[(i)]  $F$ has finitely many sides;
    \item[(ii)] for each pair of  distinct sides $s$ and $s'$ of $F$, their Euclidean closures
$\overline{s}$ and $\overline{s'}$ in $\mathbb{D}\cup\partial\mathbb{D}$
satisfy either $\overline{s}\cap\overline{s'}=\emptyset$,  or $\overline{s}\cap\overline{s'}=\left\{ p\right\} $
and  $p$ is the parabolic fixed point of the side-pairing of $s$
and $s'$.
\end{itemize}
Let $G_{0}$ be the set of side pairings of $F$. It follows from (ii) that
$G_{0}$ is a symmetric set of free generators of $G$. We decompose
$G_{0}$ into the set of parabolic generators $P_{0}$, and the
set of hyperbolic generators $H_{0}$.  We say that $G$ is a Schottky group with parabolic elements if $P_0\neq \emptyset$.
Let $\Lambda(G)$ denote the limit of $G$, and let $\Lambda_{c}(G)$
the conical limit set of $G$. Note that the images of $F$ under
$G$ tessellate $\mathbb{D}$. The oriented geodesic ray $s_{\xi}$
from $0$ towards a conical limit point $\xi\in\Lambda_{c}(G)$ intersects
infinitely many tiles $F$, $\omega_{0}(F)$, $\omega_{0}\omega_{1}(F)$,... of $F$,
with $\omega_{i}\in G_{0}$ and $i\in\mathbb{N}$. The unique infinite
sequence $\omega(\xi)=\omega_{0}\omega_{1}\omega_{2}\cdots\in G_{0}^{\mathbb{N}\cup\{0\}}$,
which is necessarily reduced, is called the cutting sequence of $s_{\xi}$. The Bowen-Series map $T$ is for $\xi \in\Lambda_{c}(G)$ and $\omega(\xi )=\omega_{0}\omega_{1}\omega _{2}\cdots\in G_{0}^{\mathbb{N}\cup\{0\}}$
given by $T(\xi)=\omega_{0}^{-1}\left(\xi\right)$.
For each $\xi\in\Lambda_{c}(G)$  the sequence
$\omega(\xi)$ defines a sequence of blocks $B_{i}(\xi)$ such that
$\omega(\xi)=B_{1}(\xi)B_{2}(\xi)\cdots$,
where each $B_{i}(\xi)$ is either a hyperbolic generator, or a maximal
block of consecutive appearances of the same parabolic generator.
The cusp winding process $X_{k}:\Lambda_{c}(G)\rightarrow\mathbb{N}$
(\cite{frechet}) is for $k \in \mathbb{N}$ and $\xi\in\Lambda_{c}(G)$ defined by
\begin{align*}
X_{k}(\xi)=\left\{ \begin{array}{cc}
l & \text{if}\ B_{k}(\xi)=\gamma^{l}\text{ for }\gamma\in P_{0},\ \text{and }l \in \mathbb{N}\\
1 & \text{otherwise}.
\end{array}\right.
\end{align*}
Note that if $B_{1}(\xi)=\gamma^{l}$ for some $\gamma\in\Gamma_{0}$,
$l\in \mathbb{N}$,
 the projection of $s_{\xi}$
onto $\mathbb{D}/G$ spirals $l-1$ times around the cusp associated
with $\gamma$. For $\alpha\in[1,+\infty]$ we define the level sets
\begin{align*}
B(\alpha):=\left\{ \xi\in\Lambda_{c}(G):\lim_{n\to+\infty}\frac{1}{n}\sum_{i=1}^{n}X_{i}(\xi)=\alpha\right\}.
\end{align*}
The cusp winding spectrum is defined by
\begin{equation}\label{def:cuspwindingspectrum}
b:[1,+\infty]\rightarrow[0,1],\ \ b(\alpha):=\dim_{H}(B(\alpha)).
\end{equation}
Note that we have
 $1/2<\delta:=\dim_{H}(\Lambda_{c}(G))$ by \cite{beardon1971inequalities}.
 Moreover, since $F$ has funnels by (ii), we also  have $\delta<1$.

The Patterson measure $m_\delta$ is the unique probability  on $\Lambda_{c}(G)$
satisfying $\PS\circ g=|g'|^{\delta}d\PS$ for each $g\in G$. For
$\eta,\xi\in\Lambda(G)$ with $\eta\neq\xi$ let $s_{\eta,\xi}$ denote
the oriented geodesic with negative endpoint $\eta$ and positive
endpoint $\xi$. We define

\[
\density:\Lambda(G)\rightarrow\mathbb{R},\quad \density(\xi):=\int_{\left\{ \eta\in\Lambda_{c}(G):s_{\eta,\xi}\cap F\neq\emptyset\right\} }|\xi-\eta|^{-2\delta}d\PS(\eta).
\]
It is well known that the Borel measure $\PSinvariant$ on $\Lambda_{c}(G)$
given by $\PSinvariant:=\density d\PS$ is $T$-invariant \cite[Proposition 2.3]{frechet}. Let $\lambda(\PSinvariant):=\int_{\Lambda_{c}(G)}\log|T'|d\PSinvariant < +\infty$
denote the Lyapunov exponent of $T$.

For $\gamma\in P_{0}$ let  $p_{\gamma}$ be the unique fixed point of $\gamma$.
 Note that \[\density(p_{\gamma})=\int_{\Lambda_c(G)\setminus(\{\omega_1=\gamma\}\cup\{\omega_1=\gamma^{-1}\})}|\xi-p_{\gamma}|^{-2\delta}d\PS(\xi)<+\infty.\]
Let  $\width_\gamma:=|\gamma''(p_\gamma)|/2$  denote the width
of the cusp $p_{\gamma}$ \cite[p.1015]{frechet}. Note that $\Phi(p_\gamma)w_\gamma^{-\delta}$ is invariant under conjugacy of $G$ by a M\"obius transformation.
  Let $\Gamma$
be the Gamma function. We are now in the position to state our main theorem.
\begin{thm}
\label{main theore}
{Let $G$ be a Schottky group with
parabolic elements.
Then: }
\begin{align*}
   & \lim_{\alpha\rightarrow +\infty} (\delta-b(\alpha))  \alpha^{
\frac{2\delta-1}{2-2\delta}}
\\&= \frac{2-2\delta}{2\delta-1}\frac{\left(\left(\PSinvariant\left\{ X_{1}=1\right\} \right)^{1-2\delta}\sum_{\gamma\in P_{0}}(\density(p_{\gamma})\width_{\gamma}^{-\delta})^{2}\Gamma(2-2\delta)\right)^{\frac{1}{2-2\delta}}}{\lambda(\PSinvariant)}.
\end{align*}

\end{thm}
Note that in contrast to the rate of convergence of the Birkhoff
spectrum of continued fractions $b_{\text{cf}}$ in (\ref{eq:cfconv}),
the rate of convergence of the cusp winding spectrum for a
Schottky group with parabolic elements is polynomial. Note that    $(2\delta-1)/(2-2\delta)$
tends to $+\infty$ as $\delta$ tends to one.
We remark  that the constant in Theorem \ref{main theore} can be  expressed entirely in terms of the  induced Bowen-Series map derived from the Bowen-Series map $T$ (see (\ref{eq:kappa-bound})). We also note that  a constant
similar to  the one in  Theorem \ref{main theore} appeared in \cite{frechet}
(see also Lemma \ref{lemma this is important for extantion}).

    The study of the Hausdorff dimension of sets defined in terms of continued fraction digits has a long history. Jarn{\'i}k \cite{jarnik1929metrischen} showed that for each $N\in \mathbb{N}$,  the Hausdorff dimension of the sets \[F_{\le N}:=\{x\in \mathcal{I}: a_i(x)\le N, i\in \mathbb{N} \}\]
satisfies $1-\dim_H (F_{\le N}) \asymp N^{-1}$ as $N\rightarrow +\infty$,  where for two sequences of positive reals $(c_N)_{N\in \mathbb{N}}$ and $(d_N)_{N\in \mathbb{N}}$, the notation  $c_N \asymp d_N$, as $N\rightarrow +\infty$,  means that $(c_N/d_N)_{N\in\mathbb{N}}$ is bounded away from zero and infinity.    Later, Hensley \cite{hensley}  determined the asymptotics of $1-\dim_H (F_{\le N}) $  up to  $O(1/N^2)$, as  $N\rightarrow +\infty$. Recently, Das, Fishman, Simmons and Urba{\'n}ski \cite{dasfishmansimmons} have further refined this result, by giving an asymptotic expansion with an arbitrary polynomial accuracy and effectively computable constants.
 By combining \cite[Lemma 4.4]{iommi2015multifractal} with \cite[Theorem 1 and Theorem 2]{cesaratto2006hausdorff},  it follows that $\dim_H (F_{\le N})\le b_{\text{cf}}(N)$. As a consequence of Jarn\'ik's result  we have that
 $1-\dim_H (F_{\le N})$ decays with polynomial order $N^{-1}$, whereas $1-b_{\text{cf}}(N)$ decays exponentially by \eqref{eq:cfconv}.

Theorem \ref{main theore} enables us to investigate the analog sets for the cusp winding process of Schottky groups. We define, for each $N\in \mathbb{N}$, the set
\[B_{\le N}:=\{ \xi \in \Lambda_c(G) : X_i\le N, i\in \mathbb{N}\}.\] By  the same arguments as in \cite[Lemma 17]{cesaratto2006hausdorff}, we have
\begin{equation}\label{eq:jarnikanalog}
\delta -  \dim_H(B_{\le N})\asymp  N^{-(2\delta-1)}, \text{ as }
N\rightarrow +\infty.
\end{equation}
{It is not difficult to verify that for all $N\in\mathbb{N}$ we have $\dim_H(B_{\leq N})\leq b(N)$.
Theorem \ref{main theore} allows us to compare the two spectra more precisely. }
\begin{cor} We have
\[
\frac{\delta -  \dim_H( B_{\le N})}{\delta - b(N)} \asymp N^{\frac{(2\delta-1)^2}{2-2\delta  }}, \quad \text{ as }
N\rightarrow +\infty.
\]
\end{cor}
{The corollary means that the convergence rate of the cusp winding spectrum is strictly faster than that of the Hausdorff dimension of the level sets $B_{\le N}$, as $N\rightarrow +\infty$.}   %
It would be interesting to further investigate the rate of convergence in \eqref{eq:jarnikanalog}.

The Gauss map is an important example of a Markov map with a countable Markov partition.
The thermodynamic formalism and mutifractal analysis for the Gauss map and its relation to continued fraction expansions has  attracted a lot of attention. One of the main subjects is to analyze the limiting  behavior of dimension spectra defined by continued fraction digits (see
\cite{cesaratto2006hausdorff}, \cite{hensley}, \cite{iommi2015multifractal}, \cite{MR2672614},
\cite{MR2338129}, \cite{Pollicottlyapunov} and the references therein).
The geometric interpretation of the Gauss map in terms of cusp excursions for the  geodesic flow on the modular surface has motivated various analogous results
in the setting of Fuchsian groups. We refer to  \eqref{eq:jarnikanalog} and the results in   \cite{arima2024higher}, \cite{frechet}, \cite{Jaerisch2016AMA},
\cite{Kessbohmer}, and \cite{Policott}.
On the other hand, our result  for Schottky groups, is unexpected from the asymptotic result in \eqref{eq:cfconv} for continued fractions.  To the best of our knownledge, this is the first such  example.

Note that the cusp winding spectrum is the  Birkhoff spectrum of the first return map  given in  (\ref{birkhoff}). In the general theory of Birkhoff spectra for countable Markov shifts developed in \cite{iommi2015multifractal}, our Birkhoff spectrum is of the same type as the Birkhoff spectrum of continued fractions defined by (\ref{eq continued spectrum}). In particular, all the results for the Birkhoff spectrum of continued fractions obtained in \cite{iommi2015multifractal} are similar to results for  the cusp winding  spectrum. However, by investigating the convergence rate at infinity, we reveal a fundamental difference between these two spectra.
We believe that the  convergence rate of dimension spectra
 will play an important role in the classification of multifractal spectra of countable Markov shifts.

To establish our main result, we analyse the asymptotic behavior of the function $\alpha \mapsto q(\alpha)$, as $\alpha\rightarrow +\infty$ (see  Theorem \ref{thm: the results on the multifractal analysis} for the definition of $q$). The difficulty is the singularity of the thermodynamic pressure function, which is a consequence of the non-integrability of the first return time. To overcome this, we compare the derivative of the pressure function with {the polylogarithm}. Our key estimate in Lemma \ref{keylemma} is based on the continuity of the Perron-Frobenius operator and related spectral objects. This estimate allows us to invoke  Theorem \ref{lemma comparability under small perturbations} on the asymptotic expansion of the  {polylogarithm}.
Combining this with a careful analysis of the distribution of the first return map (see Lemma \ref{lemma this is important for extantion}), we obtain our main result.
{To the best of our knowledge, this is a new technique in the context of multifractal analysis. Note that it is essential to assume that Fuchsian groups satisfies  $\delta<1$. Indeed,
 for  continued fractions or Fuchsian groups of the first kind, for which the Hausdorff dimension of the limit set $\delta$ is equal to  $1$, we cannot use Theorem \ref{lemma comparability under small perturbations}  (see Remark \ref{remark1}). This is the technical reason for the qualitative difference between \eqref{eq:cfconv} and Theorem \ref{main theore}.   }

The paper is organised as follows. In Section \ref{Sec.preliminary}, we introduce the Bowen-Series map and a uniformly expanding induced system.
In Section \ref{Section Thermodynammic formalism} we collect basic results from the thermodynamic formalism for countable Markov shifts.
In Section \ref{section multifractal analysis} we prove our main theorem.

This paper supersedes the preprint \cite{arima2024polynomial}, which contains results of the  first author's master's thesis.
Mike Todd has kindly informed us about his joint work with  Iommi and Zhao related to \cite{arima2024polynomial}. Their work extends the result of \cite{arima2024polynomial} in a different direction from Theorem \ref{main theore}  of this paper.

\section{Bowen-Series map and its induced map }\label{Sec.preliminary}
{
Let $G$ be a Schottky group with parabolic elements. In the following, we fix the fundamental domain $F$  for $G$ and we denote by $G_0$ the set of side pairings of $F$.
}
The Bowen-Series map $T:\bigcup_{g\in G_{0}}\overline{\Delta_{g}}\rightarrow\partial{\mathbb{D}}$ \cite{bowen1979markov}
is defined by
\begin{align*}
T|_{\overline \Delta_g}:=g|_{\overline \Delta_g} \text
{ where }\Delta_{g}:=\lbrace\xi\in\partial\mathbb{D}:|g'(\xi)|>1\rbrace.
\end{align*}
The Bowen-Series map $T$ is well-defined by condition (ii) on the Dirichlet fundamental domain $F$.
Note that for $\xi\in\Lambda_{c}(G)$ this definition coincides with
the one given in the introduction. Moreover, with $\omega(\xi)=g_{0}g_{1}\dots$
denoting the cutting sequence of $\xi$, we have that $\omega(T\xi)=g_{1}g_{2}\dots$
and therefore $T(\Lambda_{c}(G))=\Lambda_{c}(G)$.

For $g\in G\setminus\left\{ \text{id}\right\} $ there exists a unique
$n\ge1$ and a reduced word $g_{0}\dots g_{n-1}\in G_{0}^{n}$ such
that $g=g_{0}\dots g_{n-1}$. We refer to $n$ as the word length
of $g$ and write $|g|:=n$.

For $g=g_{0}\dots g_{n-1}\in G$ with $|g|=n$ we define $\Delta_{g}:=\bigcap_{i=0}^{n-1}T^{-i}(\Delta_{g_{i}}).$
For the inducing domain
\[
\inducingdomain:=\bigcup_{h\in H_{0}}\Delta_{h}\cup\bigcup_{\gamma\in P_{0}}\bigcup_{g\in G_{0}\setminus\left\{ \gamma,\gamma^{-1}\right\} }\Delta_{\gamma g},
\]
we define the first return time $\rho:\inducingdomain\rightarrow\mathbb{N}$
to $\inducingdomain$ by $\rho(x):=\inf\{n\in\mathbb{N}:T^{n}(x)\in\inducingdomain\}.$
We then define the first return map
\begin{align*}
T_{\inducingdomain}:\inducingdomain\cap\left\{ \rho<+\infty\right\} \rightarrow\partial\mathbb{D},\quad T_{\inducingdomain}(x):=T^{\rho(x)}(x).
\end{align*}
Note that for each $n\ge 1$ we have
\[
\left\{ \rho=n\right\} = \bigcup_{g\in E_{n}}\Delta_{g},
\]
where we have set
\[
E_{n}:=\left\{ g\in G:\left|g\right|=n+2,\Delta_{g}\subset\inducingdomain,\rho|_{\Delta_{g}}=n\right\}.
\]
Therefore, with $I:=\bigcup_{n=1}^{\infty}E_{n}$, the partition
$\left(\Delta_{g}\right)_{g\in I}$ forms a countable Markov partition
of $T_{\inducingdomain}$. %

We define the incidence matrix $B:I\times I\rightarrow\{0,1\}$
by $B_{e,e'}=1$ if $\Delta_{e'}\subset T_{\inducingdomain}(\Delta_{e})$ and
$B_{e,e'}=0$ otherwise. Define the coding space
\[
\Sigma_{B}:=\lbrace\omega\in I^{\mathbb{N}\cup\{0\}}:B_{\omega_{n-1},\omega_{n}}=1,\ n\in\mathbb{N}\rbrace.
\]
We denote by $I^{n}$ $(n\in\mathbb{N})$ the set of all admissible
words of length $n$ with respect to the incidence matrix $B$ and
by $I^{*}$ the set of all admissible words which have a finite length
(i.e. $I^{*}=\cup_{n\in\mathbb{N}}I^{n}$). For convenience, put $I^{0}=\lbrace\emptyset\rbrace$.
For $\omega\in I^{n}$ we define the cylinder set of $\omega$ by
$[\omega]:=\lbrace\tau\in\Sigma_{B}:\tau_{i}=\omega_{i},0\leq i\leq n-1\rbrace$.
For $n\in\mathbb{N}$, $\omega\in I^{n}$ and $\tau\in\Sigma_{B}$
we set $\omega\tau:=\omega_{0}\cdots\omega_{n-1}\tau_{0}\tau_{1}\cdots$.
 We endow $\Sigma_{B}$
with the metric $d$ defined by $d(\omega,\omega')={e^{-k}}$ $\text{if}\ \omega_{i}=\omega_{i}'\ \text{for\ all}\ i=0,\ldots,k-1\ \text{and}\ \omega_{k}\neq\omega_{k}'$
and $d(\omega,\omega')=0$ otherwise.   Let $\sigma:\Sigma_{B}\rightarrow\Sigma_{B}$
be the left-shift map.
Since
$\overline{\Delta_{\omega}}$ is compact,   for each $\omega\in I$, it is not difficult to show that
for each $\omega=\omega_{0}\omega_{1}\cdots\in\Sigma_{B}$ the set
$\bigcap_{j=0}^{\infty}T_{\inducingdomain}^{-j}(\overline{{\Delta_{\omega_{j}}}})$
is a singleton \cite[Section 2]{Dal}. Thus, we can define the coding map $\pi:\Sigma_{B}\rightarrow \inducingdomain$
by $\pi(\omega)\in\bigcap_{j=0}^{\infty}T_{\inducingdomain}^{-j}(\overline{\Delta_{\omega_{j}}}).$
It is not difficult to see that   $\pi(\Sigma_{B})=\Lambda_{c}(G)\cap\inducingdomain$ is the maximal  $T_{\inducingdomain}$-invariant subset of $\partial\mathbb{D}$.
Moreover, the coding map $\pi$ is homeomorphism and $T_{\inducingdomain}\circ\pi=\pi\circ\sigma$.

 \section{Thermodynamic formalism for  $(\Sigma_B,\sigma)$}\label{Section Thermodynammic formalism}
 We summarize results on thermodynamic formalism for the countable Markov shift $(\Sigma_B,\sigma)$. For further details we  refer to \cite[Section 2]{mauldin2003graph} and \cite[Section 17]{urubanskinoninvertible}.
 Let $\phi:\Sigma_B\rightarrow \mathbb{R}$ be continuous.
The topological pressure of  $\phi$  \cite{mauldin2003graph} is given by
 \begin{align}     P(\phi):=\lim_{n\to+\infty}\frac{1}{n}\log \sum_{\omega\in I^n}\exp\left( \sup_{\tau\in[\omega]}\sum_{j=0}^{n-1}\phi(\sigma^j(\tau))\right)\nonumber.
 \end{align}

    We define the function $p:\mathbb{R}^2\rightarrow \mathbb{R}$ by
       $p(b,q):=P(-q\rho\circ\pi-b\log|T_\inducingdomain'\circ\pi|).$
We frequently make use of the existence of a constant $D\ge 1$ such that for each $\omega \in I$ and each $\tau \in [\omega]$ we have
\begin{equation}\label{eq:parab}
D^{-1}\le  \left|T_\inducingdomain'\circ\pi(\tau)\right|\rho^{-2}(\pi(\tau)) \le D.
\end{equation}
By \eqref{eq:parab} and \cite[Theorem 17.2.8]{urubanskinoninvertible},  we have $p(b,q)<+\infty$ if and only if $(b,q)\in \mathcal{F}:=([0,+\infty)\times(0,+\infty))\cup ((1/2,+\infty)\times\{0\})$. %

We say  $\phi:\Sigma_B \rightarrow \mathbb{R}$ is  H\"older continuous on cylinders with exponent $\beta>0$ if
$v_\beta(\phi):=
\sup_{n\geq 1}
\sup_{\omega\in I^{n}}
\sup
\{|\phi(\tau)-\phi(\tilde \tau)|/(d(\tau,\tilde\tau))^\beta
:\tau,\tilde\tau\in[\omega]\}<+\infty$.
     Since $\inducingdomain\cap \left(\bigcup_{g\in G_0}\partial \Delta_g \right)=\emptyset $ and $\#G_0<+\infty$, it follows that $T_\inducingdomain$ is uniformly expanding on $\Lambda_c(G)\cap \inducingdomain$. Combining this with standard arguments  on conformal graph-directed Markov systems involving  Koebe's distortion theorem   \cite[Section 19.3]{urubanskinoninvertible}, there exists $\beta>0$ such that the geometric potential $\log|T_\inducingdomain'\circ \pi|:\Sigma_B \rightarrow \mathbb{R}$ is H\"older continuous on cylinders with exponent $\beta$ and the coding map $\pi:\Sigma_B \rightarrow \inducingdomain \cap \Lambda_c(G)$ is H\"older continuous with exponent $\beta$.
   From now on throughout  this paper, we fix such $\beta>0$.
  We denote by $C_b(\Sigma_B)$ the space of bounded  continuous functions on $\Sigma_B$ equipped with the supremum norm $\|\cdot\|_\infty$. We endow the space $H(\Sigma_B):=\{\phi\in C_b(\Sigma_B):v_\beta(\phi)<+\infty \}$  with the norm     $\|\phi\|_\beta:=\|\phi\|_\infty+v_\beta(\phi)$ ($\phi\in H(\Sigma_B)$).
Note that $C_b(\Sigma_B)$ and $H(\Sigma_B)$ are Banach spaces.
Thus, by the same argument as in the proof of \cite[Lemma 13.6.1]{urubanskinoninvertible}, for all $(b,q)\in\mathcal{F}$ the Perron-Frobenius operator $\mathcal{L}_{b,q}:C_b(\Sigma_B)\rightarrow C_b(\Sigma_B)$, which is  for $\psi \in C_b(\Sigma_B)$ and   $\omega\in\Sigma_B$ given by
 \begin{align}\label{eq definition of the transfer operator}
   \mathcal{L}_{b,q}(\psi)(\omega):=\sum_{\tau\in \sigma^{-1}(\omega)}\exp(-q\rho(\pi(\tau))-b\log|T_\inducingdomain'(\pi(\tau))|)\psi(\tau),
\end{align}
is a bounded linear operator.  By \cite[Lemma 18.1.4]{urubanskinoninvertible}, we  have $\mathcal{L}_{b,q}(H(\Sigma_B))\subset H(\Sigma_B)$. We denote by $\mathcal{L}_{b,q}^*$ the dual operator of $\mathcal{L}_{b,q}$ acting on  the dual space $C_b^*(\Sigma_B)$.
It is easy to see that $\Sigma_{B}$ is finitely primitive \cite[Definition 17.1.4]{urubanskinoninvertible}.  Hence, we have the following fundamental facts.
\begin{thm}[{\cite[Corollary 17.7.5]{urubanskinoninvertible}}] \label{thm:conformal}
For each $(b,q)\in \mathcal{F}$ there exists a unique Borel probability eigenmeasure $\widetilde m_{b,q}$ of  $\mathcal{L}^*_{b,q}$ and its eigenvalue is $\exp(p(b,q))$.
 \end{thm}
By well-known arguments
 (see \cite[Section 17]{urubanskinoninvertible}) we have that the measure $\widetilde{m}_{b,q}$  is conformal, that is,  for each   $\omega\in I$   and $\tau \in I$ with $B_{\omega,\tau}=1$  %
we have
\begin{equation}\label{conformal}
    \widetilde m_{b,q}([\omega \tau ])
    =\exp(-p(b,q))
        \int_{[\tau]}
    \exp
    \left((-q\rho\circ\pi-b\log|T_\inducingdomain'\circ\pi|)
    (\omega\xi)\right)
    d\widetilde m_{b,q}(\xi).
\end{equation}
By combining \eqref{eq:parab} and \eqref{conformal} we obtain for all $b,q\in \mathcal{F}$, for all $l\in \mathbb{N}$ and $\omega\in E_l$
\begin{equation}\label{eq:1cyl}
       D^{-b}\exp(-p(b,q)-ql) l^{-2b}  \le \widetilde m_{b,q}([\omega]) \le D^{b}\exp(-p(b,q)-ql) l^{-2b}.
\end{equation}

\begin{thm}[{\cite[Theorem 18.1.7 and Corollary 18.1.8]{urubanskinoninvertible}}]\label{theorem spectrum properties}
 For each $(b,q)\in\mathcal{F}$ we have that
   $\exp(p(b,q))$ is an isolated and dominant eigenvalue of the Perron-Frobenius operator $\mathcal{L}_{b,q}:H(\Sigma_B)\rightarrow H(\Sigma_B)$.
  Furthermore, there exists  a unique eigenfunction $\widetilde \Phi_{b,q}\in H(\Sigma_B)$ corresponding to the eigenvalue  $\exp(p(b,q))$  such that  $\int\widetilde \Phi_{b,q} d\widetilde m_{b,q}=1$.  Moreover,  there exists a constant $C_{b,q}\ge 1$  such that $1/C_{b,q}\leq\widetilde \Phi_{b,q}\leq C_{b,q}$.
\end{thm}
Throughout this paper, for $(b,q)\in \mathcal{F}$ we denote by  $\widetilde\mu_{b,q}$ the Borel probability measure on $\Sigma_B$ given by $\widetilde\Phi_{b,q}d\widetilde m_{b,q}$,
  where $\widetilde{m}_{b,q}$ and $\widetilde{\Phi}_{b,q}$ are given by Theorems \ref{thm:conformal} and \ref{theorem spectrum properties}. Note that $\widetilde{\mu}_{b,q}$ is the unique equilibrium state for the potential $-q\rho\circ\pi-b\log|T_\inducingdomain'\circ\pi|$.

The first assertion of the following proposition can be shown by extending  \cite[Lemma 10]{cesaratto2006hausdorff} from  full shifts to finitely primitive Markov shifts. It follows from  well-known calculations used to prove the  Ionescu-Tulcea and Marinescu inequality \cite[Lemma 18.1.4]{urubanskinoninvertible}. The second assertion follows from the first and Theorem \ref{theorem spectrum properties}, by applying a continuous version of the perturbation theory for the Perron-Frobenius operator.

We endow the space of bounded liner operators on $H(\Sigma_B)$ with the operator norm.
We also endow  the dual space of $H(\Sigma_B)$ with the  dual norm  $\|\cdot\|^*_\beta$.
\begin{prop}\label{lemma continuity of the transfer}
    The map $(b,q)\mapsto \mathcal{L}_{b,q}$ is continuous on $(1/2,\delta]\times[0,1]$  with respect to the operator norm on $H(\Sigma_B)$. Moreover, we have $\lim_{(b,q)\to(\delta,0)}\|\widetilde \Phi_{\delta,0}- \widetilde\Phi_{b,q}\|_\beta=0$ and $\lim_{(b,q)\to(\delta,0)}\|\widetilde m_{\delta,0}- \widetilde m_{b,q}\|_\beta^*=0$.
\end{prop}
 By combining \eqref{eq:1cyl} with Proposition \ref{lemma continuity of the transfer}, we obtain the following $1$-cylinder approximation for  the equilibrium states $\widetilde \mu_{b,q}$.  For every compact subset $\mathcal{K}\subset \mathcal {F}$ there exists $C\ge 1$ such that for all  $b,q\in \mathcal{K}$, for all $l\in \mathbb{N}$ and  $\omega\in E_l$,
\begin{equation}\label{eq:1cyl2}
       C^{-1}\exp(-ql) l^{-2b}  \le \widetilde \mu_{b,q}([\omega]) \le C \exp(-ql) l^{-2b}.
\end{equation}

\section{Multifractal analysis for the cusp-winding process}\label{section multifractal analysis}
To investigate the cusp winding spectrum, we begin with the following observation.
Since for all $\alpha\in[1,+\infty]$ the set $B(\alpha)$ is a countable
union of bi-Lipschitz images of $B(\alpha)\cap\inducingdomain$, we
have $b(\alpha)=\dim_{H}(B(\alpha)\cap\inducingdomain)$ for all $\alpha\in[1,+\infty]$.
Since $\rho(\xi)=X_{2}(\xi)$ for each $\xi\in\inducingdomain$, we therefore have
\begin{align} \label{birkhoff}
b(\alpha)=\dim_H \left\{ \xi\in\Lambda_{c}(G)\cap\inducingdomain:\lim_{n\to+\infty}\frac{1}{n}\sum_{i=0}^{n-1}\rho\circ T_{\inducingdomain}^{i}(\xi)=\alpha\right\},\quad   \alpha\in[1,+\infty].
\end{align}
The  following theorem can be proved by the same methods as in  \cite{arima2024higher}.
\begin{thm}\label{thm: the results on the multifractal analysis}
    For each $\alpha\in(1,+\infty)$ there exists a unique $q({\alpha})\in(0,+\infty)$ such that
\[     p(b(\alpha),q(\alpha))=-q(\alpha)\alpha \text{  and  } {
\int \rho \circ \pi  d\widetilde \mu_{b(\alpha),q(\alpha)}=\alpha.}\]
    Moreover, the functions $b$ and $q$ are real-analytic on $(1,+\infty)$, $b$ is strictly increasing on  $(1,+\infty)$ and we have $\lim_{\alpha\to+\infty}b(\alpha)=\delta$.
\end{thm}

    \begin{lemma}\label{Lemma the relationship q and alpha}
    We have $\lim_{\alpha\to+\infty}p(b(\alpha),q(\alpha))=\lim_{\alpha\to+\infty}q(\alpha)\alpha=0$.
    \end{lemma}
\begin{proof}
By Bowen's formula  \cite[Theorem 19.6.4]{urubanskinoninvertible} we have  $P(-\delta\log|T_\inducingdomain'\circ \pi|)=0$.
Hence, by Theorem \ref{thm: the results on the multifractal analysis}, it suffices to show that $\lim_{\alpha\to+\infty}q(\alpha)=0$.
To prove this, take a periodic point   $x_\ell \in \inducingdomain$ satisfying $T_\inducingdomain^\ell(x_\ell)=x_\ell$ for some $\ell\ge 2$. Then we have for each $\alpha\ge 0$,
\[
0=p(b(\alpha),q(\alpha))+q(\alpha)\alpha
    \geq
    \frac{1}{\ell} \left( q(\alpha) \left(\ell \alpha -\sum_{i=0}^{\ell-1} \rho(T_\inducingdomain^i(x_\ell))\right) -b(\alpha)\log|(T_\inducingdomain^\ell)'(x_\ell)| \right).
\]
Letting $\alpha$ tend to $+\infty$ and noting that $q(\alpha)>0$ finishes the proof of the lemma.
\end{proof}

As a consequence of Proposition \ref{lemma continuity of the transfer} and Lemma \ref{Lemma the relationship q and alpha}, we have that the equilibrium states $\widetilde \mu_{b(\alpha),q(\alpha)}$ converge to $\widetilde \mu_{\delta,0}$ in the weak-star topology, as $\alpha$ tends to $+\infty$. Combining this with a standard  approximation argument, we obtain the convergence of the Lyapunov exponents
\begin{equation}\label{conv:lyapunov}
\lim_{\alpha\to+\infty}\lambda(\widetilde \mu_{b(\alpha),q(\alpha)})=\lambda(\widetilde \mu_{\delta,0}).
\end{equation}

By the uniqueness of conformal measure on $\Sigma_B$ and the invariant probability measure absolutely continuous  to the conformal measure (see Theorems \ref{thm:conformal} and \ref{theorem spectrum properties}) we obtain that
\begin{equation}\label{eq:relationship between PS and eigenmeasure}
\PSinvariantcoding=\frac{\PSinvariant\circ \pi }{\PSinvariant(\inducingdomain)}=\frac{\PSinvariant\circ \pi }{\PSinvariant(\pi(\Sigma_B))}.
\end{equation}

\begin{lemma}\label{lemma: the relationship beween b and q}
We have
\[
\lim_{\alpha\to+\infty}\frac{\delta-b(\alpha)}{(\PSinvariant(\mathcal{D})^{-1}\lambda(\PSinvariant))^{-1}\int_{\alpha}^{+\infty}
q(t)dt}=1.\]
\end{lemma}
\begin{proof}
        By Theorem \ref{thm: the results on the multifractal analysis} we have $\exp(p(b(\alpha),q(\alpha)))=\exp(-\alpha q(\alpha))$ for each  $\alpha\in(1,+\infty)$. Differentiating this equation with respect to $\alpha$ and using  Ruelle's formula (see \cite[Theorem 20.2.4]{urubanskinoninvertible}), we obtain
       $(-b'(\alpha)\lambda(\widetilde \mu_{b(\alpha),q(\alpha)})-\alpha q'(\alpha))\exp\left(-\alpha q(\alpha)\right)
       =(-q(\alpha)-\alpha q'(\alpha))\exp\left(-\alpha q(\alpha)\right)$
    and thus, $b'(\alpha)
        =q(\alpha)/\lambda(\widetilde \mu_{b(\alpha),q(\alpha)})$.
    Therefore, by Theorem \ref{thm: the results on the multifractal analysis} we have
        $\delta-b(\alpha)=\int_{\alpha}^{+\infty}
        \lambda(\widetilde \mu_{b(t),q(t)})^{-1} q(t)dt$.
Further, by \eqref{conv:lyapunov},  we have   $\lim_{\alpha\to+\infty}\lambda(\widetilde \mu_{b(\alpha),q(\alpha)})=\lambda(\widetilde \mu_{\delta,0})$.
  On the other hand, by \eqref{eq:relationship between PS and eigenmeasure}, we have $\lambda(\widetilde\mu_{\delta,0})=\PSinvariant(\inducingdomain)^{-1}\int_{\inducingdomain} \log|T_\inducingdomain'|d\PSinvariant$.
 By \cite[Proposition 2.3]{frechet}, the Bowen-Series map $T$ is ergodic and conservative with respect to $\PSinvariant$. Thus, by Kac's formula, we obtain $\int_{\inducingdomain} \log|T_\inducingdomain'|d\PSinvariant=\lambda(\PSinvariant)$.
 \end{proof}

\begin{lemma}\label{keylemma}
For every $\epsilon>0$ there exists a constant $C_{1}>0$ such that
for all $(b,q)\in[1/2+\epsilon,\delta]\times(0,1]$ and for all $l\ge1$ we have
\begin{align*}
&\left|\PSinvariantcoding(\{\rho\circ\pi=l\})-e^{p(b,q)+ql}\widetilde{\mu}_{b,q}\left(\{\rho\circ\pi=l\}\right)\right|
\\&\le C_{1}l^{-2b}\left(\|\widetilde{\Phi}_{\delta,0}-\widetilde{\Phi}_{b,q}\|_{\beta}+|\delta-b|\left(\log l+\log C_{1}\right)+\|\PScoding-\widetilde{m}_{b,q}\|_{\beta}\right).
\end{align*}

\end{lemma}

\begin{proof}
 For  each  $\omega\in I$ we let  $I_\omega:=\{\tau\in I:B_{\omega,\tau}=1\}$. By the conformality of $\widetilde m_{\delta,0}$ and  $\widetilde m_{b,q}$ (see \eqref{conformal})
we have
\begin{align*}
 & \PSinvariantcoding\left(\{\rho\circ\pi=l\}\right)-e^{p(b,q)+ql}\widetilde{\mu}_{b,q}\left(\{\rho\circ\pi=l\}\right)\\
= & \sum_{\omega\in E_{l}}\sum_{\tau\in I_{\omega}}\Big(\int_{[\tau]}\widetilde{\Phi}_{\delta,0}(\omega\xi)|T_{\inducingdomain}'(\pi(\omega\xi))|^{-\delta}d\PScoding(\xi)\\
  & \qquad\qquad\qquad\qquad {}-\int_{[\tau]}\widetilde{\Phi}_{b,q}(\omega\xi)|T_{\inducingdomain}'(\pi(\omega\xi))|^{-b}d\widetilde{m}_{b,q}(\xi)\Big).
\end{align*}
By the mean value theorem, we have for each $\omega\in E_{l}$, $\tau\in I_{\omega}$
and $\xi\in[\tau]$,  with $D$ denoting the constant from \eqref{eq:parab},
\begin{align*}
\left||T_{\inducingdomain}'(\pi(\omega\xi))|^{-\delta}-|T_{\inducingdomain}'(\pi(\omega\xi))|^{-b}\right| & \leq\max_{x\in[b,\delta]}\left||T'_{\inducingdomain}(\pi(\omega\xi))|^{-x}\log|T'_{\inducingdomain}(\pi(\omega\xi))|^{-1}\right||\delta-b|\\
 & \le D^{b}l^{-2b}(2\log l+\log D)|\delta-b|.
\end{align*}
By the triangle inequality we estimate
\begin{align*}
 & \left|\PSinvariantcoding(\{\rho \circ\pi=l\})-e^{p(b,q)+ql}\widetilde{\mu}_{b,q}\left(\{\rho\circ\pi=l\}\right)\right|\\
\le & \sum_{\omega\in E_{l}}\sum_{\tau\in I_{\omega}}\left(\int_{[\tau]}\left|\widetilde{\Phi}_{\delta,0}(\omega\xi)-\widetilde{\Phi}_{b,q}(\omega\xi)\right||T_{\inducingdomain}'(\pi(\omega\xi))|^{-\delta}d\PScoding(\xi)\right.\\
 & +\int_{[\tau]}\widetilde{\Phi}_{b,q}(\omega\xi)\left||T_{\inducingdomain}'(\pi(\omega\xi))|^{-\delta}-|T_{\inducingdomain}'(\pi(\omega\xi))|^{-b}\right|d\PScoding(\xi)\\
 & +\left.\left|\int_{[\tau]}\widetilde{\Phi}_{b,q}(\omega\xi)|T_{\inducingdomain}'(\pi(\omega\xi))|^{-b}d\PScoding(\xi)-\int_{[\tau]}\widetilde{\Phi}_{b,q}(\omega\xi)|T_{\inducingdomain}'(\pi(\omega\xi))|^{-b}d\widetilde{m}_{b,q}(\xi)\right|\right)\\
\le & \quad D\#(E_{l})l^{-2\delta}\|\widetilde{\Phi}_{\delta,0}-\widetilde{\Phi}_{b,q}\|_{\beta}
\\&+\sup_{(b,q)\in[1/2+\epsilon,\delta]\times\left[0,1\right]}\|\widetilde{\Phi}_{b,q}\|_{\beta}D^{b}l^{-2b}(2\log l+\log D)|\delta-b| \\&+\sup_{(b,q)\in[1/2+\epsilon,\delta]\times\left[0,1\right]}\|\widetilde{\Phi}_{b,q}\|_{\beta}Dl^{-2b}\|\PScoding-\widetilde{m}_{b,q}\|_{\beta}
\end{align*}

Since $\sup_{(b,q)\in[1/2+\epsilon,\delta]\times\left[0,1\right]}\|\widetilde{\Phi}_{b,q}\|_{\beta}<\infty$
by Proposition \ref{lemma continuity of the transfer} and $\sup_{l}\#(E_{l})\le2(\#G_{0})^{3}<\infty$,
the proof is complete.
\end{proof}

The following theorem follows from  \cite[p.408, Theorem VI.7]{flajolet2009analytic} and its proof.
{\begin{thm}\label{lemma comparability under small perturbations}
For each  $1/2<\beta<1$ we have
 \begin{enumerate}[(i)]
\item
\[
\lim_{(b,q)\to (\beta,0)}
q^{2-2b}\sum_{l=1}^\infty l^{1-2b}e^{-ql}
= \Gamma(2-2\beta).
\]

\item
\[
\lim_{(b,q)\to (\beta,0)}
\frac{q^{2-2b}}{-\log q}
\sum_{l=1}^\infty l^{1-2b}e^{-ql}\log l
= \Gamma(2-2\beta).
\]
\end{enumerate}

\end{thm}
\begin{rem}\label{remark1}
We will use Theorem \ref{lemma comparability under small perturbations} with $\beta=\delta$. Note that
for Theorem \ref{lemma comparability under small perturbations} to hold, the condition $\beta<1$ is essential.
\end{rem}
}

The following lemma will be used  in the  proof of the main theorem.
\begin{lemma}[{\cite[Lemma 2.5]{frechet}}]
\label{lemma this is important for extantion} %
We have
\[
\lim_{n\to+\infty}n^{2\delta}\PSinvariant(\{\xi\in\inducingdomain\cap\Lambda_{c}(G):\rho(\xi)=n\})=\sum_{\gamma\in P_{0}}\left(\density(p_{\gamma})\width^{-\delta}\right)^{2}.
\]
\end{lemma}
It follows from \eqref{eq:relationship between PS and eigenmeasure} and Lemma \ref{lemma this is important for extantion} that
\begin{equation}\label{eq:kappa-bound}
c:=\lim_{l\rightarrow +\infty }\widetilde{\mu}_{\delta,0
 }\left\{ \rho\circ\pi=l\right\} l^{2\delta} =\frac{1}{\PSinvariant(\inducingdomain)}\sum_{\gamma\in P_{0}}\left(\density(p_{\gamma})\width^{-\delta}\right)^{2}.
\end{equation}
We are now in the position to prove our main theorem.

\emph {Proof of Theorem $\ref{main theore}$.}
{By Theorem \ref{thm: the results on the multifractal analysis} we have $\int \rho \circ \pi  d\widetilde \mu_{b(\alpha),q(\alpha)}=\alpha$. Lemma \ref{Lemma the relationship q and alpha} allows us to apply \eqref{eq:1cyl2} with a constant $C$ independent of $\alpha$. Hence, we have  }
\begin{align}
\alpha\asymp
\sum_{l=1}^{\infty}e^{-q(\alpha)l}l^{1-2b(\alpha)}\label{eq:alpha-formula},\quad \text{ as } \alpha\rightarrow +\infty.
\end{align}
Hence, by  Theorem \ref{lemma comparability under small perturbations} (i), we have
\begin{align}\label{eq q b alpha}
    q(\alpha)\asymp\alpha^{-1/(2-2b(\alpha))},\text{ as }\alpha\rightarrow+\infty.
\end{align}
Consequently,  Lemma \ref{lemma: the relationship beween b and q}
implies
that
$\delta-b(\alpha)\rightarrow 0$ polynomially fast, and hence,
\begin{equation}
\lim_{\alpha\rightarrow+\infty}(\delta-b(\alpha))\log q(\alpha)=0.\label{eq:0}
\end{equation}
{
Moreover, by combining \eqref{eq:alpha-formula}, \eqref{eq q b alpha} and  \eqref{eq:0}, we have
\begin{align}\label{eq3}
    \alpha \asymp \sum_{l=1}^{\infty} e^{-q(\alpha)l}l^{1-2b(\alpha)} \asymp  q(\alpha)^{-(2-2\delta )}  , \text{ as }\alpha\to+\infty.
\end{align}
}
Combining (\ref{eq:0})
with  Theorem \ref{lemma comparability under small perturbations} (ii)
shows that
\begin{equation} \label{eq:5-1}
\lim_{\alpha\to+\infty}q(\alpha)^{2-2\delta}
\sum_{l=1}^{\infty}l^{1-2b(\alpha)}e^{-q(\alpha)l}|\delta-b(\alpha)|\log l=0 .
\end{equation}
Our main technical task will be  to show that
\begin{equation}
\lim_{\alpha\to+\infty}q(\alpha)^{2-2\delta}\left|\alpha-
{c}\sum_{l=1}^{\infty}e^{-q(\alpha)l}l^{1-2{\delta}}\right|=0.\label{eq:1}
\end{equation}
Then, by Theorem \ref{lemma comparability under small perturbations} (i),
we have
\[\lim_{\alpha\rightarrow+\infty}\alpha q(\alpha)^{2-2\delta}=
{c}\Gamma(2-2\delta),
\]
and Lemma \ref{lemma: the relationship beween b and q}
 completes the proof of our main theorem.

It remains  to prove (\ref{eq:1}).
{By Lemma   \ref{Lemma the relationship q and alpha} and  \eqref{eq3}, it follows that  \eqref{eq:1} is equivalent to }
\begin{equation}
\lim_{\alpha\to+\infty}q(\alpha)^{2-2\delta}
\left|e^{p(b(\alpha),q(\alpha))}\alpha-
{c}\sum_{l=1}^{\infty}e^{-q(\alpha)l}l^{1-2{\delta}}\right|=0.
\label{eq:2}
\end{equation}
To prove (\ref{eq:2}), we use that, by Theorem \ref{thm: the results on the multifractal analysis} we have
\[
\alpha=\int \rho\circ\pi d\widetilde \mu_{b(\alpha),q(\alpha)}=\sum_{l=1}^{\infty}l\widetilde{\mu}_{b(\alpha),q(\alpha)}\left\{ \rho\circ\pi=l\right\}.
\] Then, using the  triangle inequality and  Lemma  \ref{keylemma} we obtain the following upper bound of (\ref{eq:2}).
\begin{align*}
 & \sum_{l=1}^{\infty}\left|e^{p(b(\alpha),q(\alpha))}l\widetilde{\mu}_{b(\alpha),q(\alpha)}\left\{ \rho\circ\pi=l\right\} -%
 {c}e^{-q(\alpha)l}l^{1-2\delta}\right|\\
\le & \sum_{l=1}^{\infty}\Bigg(\left|e^{p(b(\alpha),q(\alpha))}l\widetilde{\mu}_{b(\alpha),q(\alpha)}\left\{ \rho\circ\pi=l\right\} -\widetilde{\mu}_{\delta,0}\left\{ \rho\circ\pi=l\right\} le^{-q(\alpha)l}\right| \\
 &+ \left|\left(\widetilde{\mu}_{\delta,0}\left\{ \rho\circ\pi=l\right\} l^{2\delta}-%
 {c}\right)e^{-q(\alpha)l}l^{1-2\delta}\right|\Bigg)\\
\le & \sum_{l=1}^{\infty}C_{1}l^{1-2b(\alpha)}e^{-q(\alpha)l}\Bigg( \|\widetilde{\Phi}_{\delta,0}-\widetilde{\Phi}_{b(\alpha),q(\alpha)}\|_{\beta}+|\delta-b(\alpha)|\left(\log l+\log C_{1}\right) \\
 &    + \|\PScoding-\widetilde{m}_{b(\alpha),q(\alpha)}\|_{\beta}+\left|\widetilde{\mu}_{\delta,0
 }\left\{ \rho\circ\pi=l\right\} l^{2\delta}-%
{c}\right|\Bigg).
\end{align*}
Since the $\beta$-norms of the right-hand side converge to zero by Proposition
\ref{lemma continuity of the transfer}, {the estimate in  \eqref{eq:2} now follows from \eqref{eq3} and \eqref{eq:5-1}.}
 The proof is complete.
\qed

\subsection*{Acknowledgments}
YA was supported by the JSPS KAKENHI 25KJ1382.  JJ was supported by the JSPS KAKENHI 24K06777.

\end{document}